\documentclass[12pt]{article}
\usepackage[utf8]{inputenc}
\usepackage[top=2.54cm, bottom=2.54cm, left=2.80cm, right=2.80cm]{geometry}
\usepackage{amsmath}
\usepackage{amssymb}
\usepackage{amsthm}
\usepackage{fancyhdr}
\usepackage{latexsym}
\usepackage{mathrsfs}
\usepackage{wasysym}
\usepackage{fancyhdr}
\usepackage{float}
\usepackage{graphicx}
\usepackage[numbers,sort&compress]{natbib}
\usepackage{setspace}
\allowdisplaybreaks[4]

\newtheorem{theorem}{\bf Theorem}[section]
\newtheorem{lemma}[theorem]{Lemma}
\newtheorem{pro}[theorem]{Proposition}
\newtheorem{Def}[theorem]{Definition}

\newtheorem{conj}[theorem]{Conjecture}

\begin{document}
\begin{spacing}{1.1}
\title{Counterexamples to the Lov\'asz--Plummer conjecture}
\author{Cheng Zhao$^{a}$, Lei Zhang$^{a,b,c}$\thanks {Email address: shuxuezhanglei@163.com.}\\
\small $^a$Department of Mathematics and Statistics, Qinghai Normal University,\\ \small Xining, China\\
\small $^b$Academy of Plateau, Science and Sustainability, Xining, China\\
\small $^c$The State Key Laboratory of Tibetan Information Processing and Application, \\
\small Xining, China\\}
\date{}
\maketitle
\begin{abstract}
In 1986, Lov\'asz and Plummer proposed the Lov\'asz--Plummer conjecture in their monograph \textit{Matching Theory} [Ann. Discrete Math. 29 (1986)]. The conjecture states that for every fixed integer $r\geq 3$, the number of perfect matchings in an $r$-regular matching-covered graph has a uniform exponential lower bound in terms of its order. The cubic case of this conjecture was settled by Esperet et al. [Adv. Math. 227 (2011), 1646--1664]. In this paper, we disprove the conjecture by constructing counterexamples for every $r\geq 4$. Furthermore, we prove that for every fixed integer $r\geq 4$, $f_r(n)=\exp(\Theta_r(\sqrt n))$ as $n$ tends to infinity through even integers, where $f_r(n)$ denoted by the minimum number of perfect matchings among all $r$-regular simple matching-covered graphs of order $n$. 
\end{abstract}

{\bf AMS}\,: 05C70; 05C35; 05C30


\section{Introduction}

\noindent

Counting perfect matchings is an important problem in graph theory. A natural question is whether certain conditions on a graph ensure that its number of perfect matchings grows exponentially with its number of vertices. A matching-covered graph is a connected graph with at least two vertices in which every edge belongs to a perfect matching. We write $M(G)$ for the number of perfect matchings of a graph $G$. In their monograph \textit{Matching Theory}, Lov\'asz and Plummer proposed the following conjecture~\cite[Conjecture 8.1.8]{LovaszPlummer1986}.

\begin{conj}[Lov\'asz--Plummer]\label{conj1.1}
For every integer $r\geq 3$, there are constants $c_1(r)>1$ and $c_2(r)>0$, depending only on $r$, such that every $r$-regular matching-covered graph $G$ satisfies
\begin{equation*}
M(G)\geq c_2(r)c_1(r)^{|V(G)|}.
\end{equation*}
Moreover, these constants can be chosen so that $c_1(r)\to\infty$ as $r\to\infty$.
\end{conj}

The cubic case of this conjecture was settled by Esperet, Kardo\v{s}, King, Kr\'al', and Norine~\cite{Esperet2011}. They proved that every bridgeless cubic graph $G$ has at least $2^{|V(G)|/3656}$ perfect matchings. This result gives a uniform exponential lower bound in the cubic case. It is then natural to ask whether a similar bound holds for larger values of $r$.

In this paper, we study the case $r\geq 4$ and show that the proposed exponential lower bound fails for every such $r$. Our first result is as follows.

\begin{theorem}\label{Th1.2}
For every fixed integer $r\geq 4$, there is a sequence of $r$-regular simple matching-covered graphs $G_m$ such that, as $m\to\infty$,
\begin{equation*}
|V(G_m)|=\Theta_r(m^2), \qquad \log M(G_m)=\Theta_r(m).
\end{equation*}
Thus,
\begin{equation*}
M(G_m)=\exp\!\left(\Theta_r\!\left(\sqrt{|V(G_m)|}\right)\right).
\end{equation*}
The constants in $\Theta_r$ depend only on $r$, not on $m$.
\end{theorem}

By Theorem~\ref{Th1.2},
\begin{equation*}
	\lim_{m\to\infty}\frac{\log M(G_m)}{|V(G_m)|}=0.
\end{equation*}
Therefore, for every fixed $r\geq 4$, there are no constants $c_1(r)>1$ and $c_2(r)>0$ for which the lower bound in Conjecture~\ref{conj1.1} holds for all $r$-regular matching-covered graphs.

The main idea of the construction is to use tight odd cuts to control the choices of perfect matchings between different parts of the graph. Every perfect matching meets each tight odd cut in exactly one edge. This allows us to estimate the total number of perfect matchings while ensuring that the graph is regular, simple, and matching-covered.

Theorem~\ref{Th1.2} raises a natural question. How small can the number of perfect matchings in an $r$-regular simple matching-covered graph of order $n$ be? Let $f_r(n)$ denote this minimum whenever such a graph exists. Our next result gives the order of growth of $\log f_r(n)$.

\begin{theorem}\label{thm:growth}
For each fixed integer $r\geq 3$, as $n$ tends to infinity through even integers, we have
\begin{equation*}
f_r(n)=
 \begin{cases}
  \exp(\Theta(n)), & r=3,\\
  \exp(\Theta_r(\sqrt n)), & r\geq 4.
 \end{cases}
\end{equation*}
\end{theorem}
The cubic case follows from the result of Esperet et al.~\cite{Esperet2011} and a simple upper bound. For $r\geq 4$, we first show how to use the graphs $G_m$ to get an upper bound for every sufficiently large even order. To prove the lower bound, we use the perfect matching polytope and a family of small odd cuts.

Section~\ref{sec:pre} gives the notation and some known results. In Sections~\ref{sec:construction} and~\ref{sec:bounds}, we construct the graphs $G_m$ and count their perfect matchings. In Section~\ref{sec:growth}, we prove Theorem~\ref{thm:growth}.

\section{Preliminary}\label{sec:pre}

\noindent

All graphs are finite and undirected. They are simple unless stated otherwise. When we contract a set of vertices, we delete loops and keep parallel edges. We count these edges separately. Write $V=V(G)$, $E=E(G)$, $n=|V|$ and $p=|E|$. We use $d_G(v)$ for the degree of $v$ and $\delta(G)$ for the minimum degree of $G$. For $U\subseteq V$, let $G[U]$ be the subgraph induced by $U$ and let $G-U=G[V\setminus U]$. For other notation, we refer to Bondy and Murty~\cite{BM}.

For an even integer $n$, let $\mathcal{G}_r(n)$ be the family of all $r$-regular simple matching-covered graphs of order $n$. If this family is nonempty, let
\begin{equation*}
f_r(n)=\min\{M(G):G\in\mathcal{G}_r(n)\}.
\end{equation*}
We use $\log$ for the natural logarithm. For $r\geq 4$, let $d=r-1$ and let $s=2$ if $r$ is even and $s=3$ if $r$ is odd. Throughout the proof, $r$ is fixed and the constants in $O_r$ and $\Theta_r$ may depend on $r$ only.

\begin{Def}\label{Def2.1}
	For a vertex set $U\subseteq V(G)$, let
	\begin{equation*}
	\delta_G(U)=\{uv\in E(G):u\in U,\ v\notin U\}.
    \end{equation*}
	If $|U|$ is odd, then $\delta_G(U)$ is called an \emph{odd cut}. If every perfect matching of $G$ intersects $\delta_G(U)$ in exactly one edge, then $\delta_G(U)$ is called a \emph{tight cut}.
\end{Def}

We write $\delta_G(v)$ for $\delta_G(\{v\})$. For disjoint sets $A,B\subseteq V$, let $E_G(A,B)$ be the set of edges between them. The sets $U$ and $V\setminus U$ are the shores of $\delta_G(U)$. Two cuts cross if each shore of one meets both shores of the other. An odd cut is nontrivial if both shores have at least three vertices. In an $r$-regular graph, we call an odd cut small if it has fewer than $r$ edges.

\begin{lemma}\label{lem2.2}
	Let $M$ be a perfect matching of a graph $G$. For any $U\subseteq V(G)$, we have
	\begin{equation*}
		|M\cap\delta_G(U)|\equiv |U|\pmod{2}.
	\end{equation*}
\end{lemma}

\begin{proof}
	Let $M[U]$ be the set of edges in $M$ with both endpoints in $U$. Counting the vertices in $U$ covered by $M$, we get
	\begin{equation*}
		|U|=2|M[U]|+|M\cap\delta_G(U)|.
	\end{equation*}
	Taking both sides modulo $2$, we get the result.
\end{proof}

We use the following standard result (see \cite{Harris2008}, Theorem 1.58).
\begin{lemma}\label{lem2.3}
	Let $F$ be a graph with an even number $n$ of vertices. If
	\begin{equation*}
		\delta(F)\geq \frac{n}{2},
	\end{equation*}
	then $F$ has a perfect matching.
\end{lemma}

\begin{proof}
	Let $D$ be a maximum matching of $F$. Suppose that $D$ is not perfect. Then there are at least two vertices $u$ and $v$ not covered by $D$. All vertices not covered by $D$ form an independent set, since otherwise we could add an edge to $D$.

	For any edge $ab\in D$, there are at most two edges between $\{u,v\}$ and $\{a,b\}$. Otherwise, there would be two edges with no common endpoint, and we could replace $ab$ by these two edges to get a larger matching. Therefore, we have
	\begin{equation*}
		d_F(u)+d_F(v)\leq 2|D|\leq n-2.
	\end{equation*}
	On the other hand, the minimum degree condition gives
	\begin{equation*}
		d_F(u)+d_F(v)\geq n.
	\end{equation*}
	This is a contradiction. Hence, $D$ is a perfect matching.
\end{proof}

Let $\mathcal{M}(G)$ be the set of all perfect matchings of $G$, so that $M(G)=|\mathcal{M}(G)|$. For $F\subseteq E$, let $I_F$ be its incidence vector and put $x(F)=\sum_{e\in F}x_e$.

The perfect matching polytope $\mathcal{P}(G)$ is the convex hull of all $I_N$ with $N\in\mathcal{M}(G)$. In other words, $x\in\mathcal{P}(G)$ if and only if
\begin{equation*}
x=\sum_{N\in\mathcal{M}(G)}p_N I_N,\qquad p_N\geq 0,\qquad \sum_N p_N=1.
\end{equation*}
We call such a vector $x$ feasible. We use the following form of Edmonds' theorem.

\begin{lemma}[\cite{Edmonds1965}]\label{lem:edmonds}
Let $G$ have even order. A vector $x\in\mathbb{R}^{E}$ is feasible if and only if
\begin{equation*}
x_e\geq 0\quad(e\in E),\qquad x(\delta_G(v))=1\quad(v\in V),\qquad x(C)\geq 1\quad(C\text{ an odd cut}).
\end{equation*}
\end{lemma}

For a feasible vector $x$, an odd cut $C$ is called $x$-tight if $x(C)=1$. By Lemma~\ref{lem2.2}, each perfect matching meets $C$ at least once. Thus every matching $N$ with $p_N>0$ meets each $x$-tight cut exactly once. Other perfect matchings may meet it more than once.

For a feasible vector $y$, let $U(y)$ be the space of all vectors $u$ such that $y+tu$ and $y-tu$ are feasible for all sufficiently small $t>0$. By Lemma~\ref{lem:edmonds}, these directions preserve all constraints that hold with equality at $y$.

For a matching-covered graph $G$, define its fractional covering number by
\begin{equation*}
\tau_f(G)=\min\left\{\sum_{N\in\mathcal{M}(G)}w_N : w_N\geq 0,\quad \sum_{N\ni e}w_N\geq 1\text{ for every }e\in E\right\}.
\end{equation*}
We write $\tau=\tau_f(G)$ when the graph is clear.

For a graph $F$ of maximum degree at most $r$, define its degree deficit by
\begin{equation*}
D(F)=\sum_{v\in V(F)}(r-d_F(v))=r|V(F)|-2|E(F)|.
\end{equation*}
In particular, $D(G[S])=|\delta_G(S)|$ if $G$ is $r$-regular. For a vertex $v$ of $F$ we have
\begin{equation}\label{eq:delete}
 D(F-v)=D(F)-r+2d_F(v).
\end{equation}

We use the following result of Kotzig.
\begin{lemma}[\cite{Kotzig1959}]\label{lem:kotzig}
If a nonempty connected graph has a unique perfect matching, then some edge of this matching is a bridge.
\end{lemma}

\section{The construction}\label{sec:construction}

\noindent

In this section, we construct a sequence of graphs that satisfy the assumptions of Conjecture~\ref{conj1.1}. More precisely, we construct connected, $r$-regular, simple matching-covered graphs whose numbers of perfect matchings do not satisfy the uniform exponential lower bound in the conjecture. The construction is divided into several steps. First, we construct some basic subgraphs. Then, we use these subgraphs to build different parts of the graphs. Finally, we join these parts together in a special way. The way of joining them must ensure that the resulting graph is still connected, simple, $r$-regular, and matching-covered. It must also keep the required structure of perfect matchings.
\subsection{Construction of odd-order auxiliary graphs}
Fix $r\geq 4$ and a positive integer $m$. Recall that
\begin{equation*}
	d=r-1,\qquad s=\begin{cases}2,&\text{if }r\text{ is even},\\3,&\text{if }r\text{ is odd}.\end{cases}
\end{equation*}
Note that $r-s\geq 2$. We construct a connected graph $B$ with a set $P$ of $s$ specified vertices. These vertices are called the \emph{interface vertices}.

When $r$ is even, take the complete graph $K_{r+1}$, choose two vertices $u$ and $v$, and delete the edge $uv$. Set
\begin{equation*}
	B=K_{r+1}-uv,\qquad P=\{u,v\}.
\end{equation*}
When $r$ is odd, choose three vertices from $K_{r+2}$ and let $P$ be the set of these vertices. Delete the three edges between the vertices in $P$. The remaining $r-1$ vertices form an even set. Choose a perfect matching among these vertices and delete all its edges.

In both cases, the resulting graph satisfies
\begin{equation*}
	|V(B)|=r+s-1.
\end{equation*}
Thus, $B$ has odd order. The vertices in $P$ form an independent set. Each vertex in $P$ has degree $r-1$, while every other vertex has degree $r$. In both cases, the graph $B$ is connected.

The following lemma shows that, after deleting any interface vertex, every edge of the remaining graph can still be included in a perfect matching.
\begin{lemma}\label{lem3.1}
	For every $p\in P$, the graph $B-p$ has a perfect matching, and every edge of $B-p$ belongs to some perfect matching of $B-p$.
\end{lemma}

\begin{proof}
	First, suppose that $r$ is even. Then $B-p$ is the complete graph $K_r$. Take any edge $xy$ in $B-p$. After deleting $x$ and $y$, the remaining graph has an even number of vertices. Since it is complete, we can pair these vertices in any way. Together with the edge $xy$, these edges form a perfect matching of $B-p$. Thus, the result holds.

	Now suppose that $r$ is odd. Fix $p\in P$ and an edge $xy\in E(B-p)$. Let
	\begin{equation*}
		F=B-\{p,x,y\}.
	\end{equation*}
	The graph $F$ has $r-1$ vertices. Every remaining ordinary vertex has degree at least $r-3$, since at most three vertices have been deleted. Every remaining interface vertex has degree at least $r-3$ as well, since the interface vertices form an independent set. Therefore,
	\begin{equation*}
		\delta(F)\geq r-3.
	\end{equation*}
	Since $r\geq 5$, we have
	\begin{equation*}
		r-3\geq\frac{r-1}{2}=\frac{|V(F)|}{2}.
	\end{equation*}
	By Lemma~\ref{lem2.3}, $F$ has a perfect matching. Adding the edge $xy$ to this matching gives a perfect matching of $B-p$ containing $xy$.

	Since $xy$ was chosen arbitrarily, every edge of $B-p$ belongs to some perfect matching of $B-p$. This completes the proof.
\end{proof}
\subsection{Construction of the end parts}
Take $m$ pairwise disjoint copies of $B$, denoted by $B_1,B_2,\ldots,B_m$. Also take $m+1$ vertices $a_0,a_1,\ldots,a_m$, which are different from all vertices in these copies. For each $i=1,2,\ldots,m$, choose one interface vertex of $B_i$ and join it to $a_{i-1}$. Join each of the other $s-1$ interface vertices of $B_i$ to $a_i$. Let $T$ be the resulting graph.

For each $B_i$, the set of its neighbors outside $B_i$ is exactly $\{a_{i-1},a_i\}$. There are no edges between different copies of $B$. Since $B$ is connected, $T$ is also connected.
\begin{figure}[htbp]
	\centering
	\setlength{\unitlength}{1mm}
	\linethickness{0.6pt}

	\newcommand{\partboxnode}[1]{%
		\put(0,0){\line(1,0){5}}
		\put(5,-2.8){\line(0,1){5.6}}
		\put(15,-2.8){\line(0,1){5.6}}
		\put(5.7,3.5){\line(1,0){8.6}}
		\put(5.7,-3.5){\line(1,0){8.6}}
		\qbezier(5,2.8)(5,3.5)(5.7,3.5)
		\qbezier(5,-2.8)(5,-3.5)(5.7,-3.5)
		\qbezier(14.3,3.5)(15,3.5)(15,2.8)
		\qbezier(14.3,-3.5)(15,-3.5)(15,-2.8)
		\qbezier(14.825,3.325)(17.4125,1.6625)(20,0)
		\qbezier(14.825,-3.325)(17.4125,-1.6625)(20,0)
		\put(10,0){\makebox(0,0){$B_{#1}$}}%
	}

	\begin{picture}(86,13)(-3,-9)
		\put(0,0){\partboxnode{1}}
		\put(20,0){\partboxnode{2}}
		\put(40,0){\partboxnode{3}}
		\put(60,0){\partboxnode{4}}

		\multiput(0,0)(20,0){5}{\circle*{0.85}}

		\put(0,-4){\makebox(0,0){$a_0$}}
		\put(20,-4){\makebox(0,0){$a_1$}}
		\put(40,-4){\makebox(0,0){$a_2$}}
		\put(60,-4){\makebox(0,0){$a_3$}}
		\put(80,-4){\makebox(0,0){$a_4$}}
	\end{picture}

	\caption{A schematic view of the end parts. The interiors of the copies are omitted.}
	\label{fig:end-parts}
\end{figure}
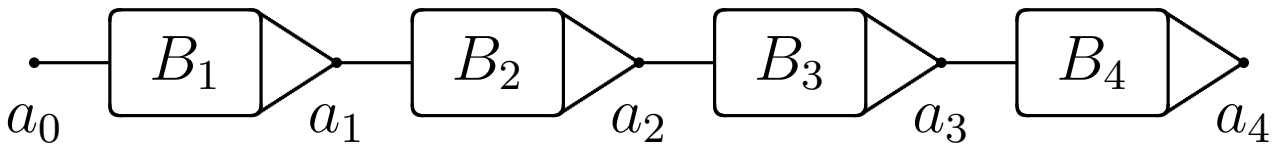

The following lemma describes how a perfect matching of a graph $G$ meets a copy of $T$.
\begin{lemma}\label{lem3.2}
	Let $T$ be an induced subgraph of $G$, and suppose that only $a_0,\ldots,a_m$ may be adjacent to vertices outside $T$. If $G$ has a perfect matching, then every perfect matching of $G$ contains exactly one edge joining a vertex of $T$ to a vertex outside $T$.

	Moreover, for each $j\in\{0,\ldots,m\}$, the graph $T$ has a matching that covers all vertices except $a_j$. For such a matching, the vertex outside $B_i$ matched to each copy $B_i$ is given by
	\begin{equation}\label{eq1}
		\begin{cases}
			a_{i-1}, & 1\leq i\leq j,\\
			a_i, & j<i\leq m.
		\end{cases}
	\end{equation}
	Furthermore, every edge of $T$ belongs to a matching that leaves exactly one vertex $a_j$ uncovered.
\end{lemma}
\begin{proof}
	Let $M$ be any perfect matching of $G$. Since $B_i$ has odd order, by Lemma~\ref{lem2.2}, we have
	\begin{equation*}
		|M\cap\delta_G(V(B_i))|\equiv 1\pmod{2}.
	\end{equation*}
	The endpoints outside $B_i$ of these matching edges can only be $a_{i-1}$ and $a_i$. Each of these vertices can be used at most once. Therefore,
	\begin{equation*}
		|M\cap\delta_G(V(B_i))|=1.
	\end{equation*}
	The outside endpoints used by different copies of $B$ are all different. There are $m$ such endpoints, while there are $m+1$ vertices $a_0,\ldots,a_m$. Thus, exactly one of these vertices is not matched to any copy of $B$. Since there are no edges between the vertices $a_0,\ldots,a_m$, this vertex must be matched to a vertex outside $T$. Therefore, every perfect matching of $G$ contains exactly one edge joining $T$ to $G\setminus T$.

	We now consider a matching inside $T$ that leaves $a_j$ uncovered. By the same parity argument, each $B_i$ uses exactly one edge to either $a_{i-1}$ or $a_i$. If $j>0$, then $a_0$ must be matched to $B_1$. If $a_{k-1}$ is matched to $B_k$ and $k<j$, then $a_k$ cannot be matched to $B_k$. Hence, it must be matched to $B_{k+1}$. By induction, the first $j$ copies are all matched to their left vertices.

	Using the same argument from $a_m$ to the left, we see that when $i>j$, $B_i$ is matched to $a_i$. This gives the matching pattern in~(\ref{eq1}).

	Conversely, fix $j$ and choose one interface edge in each copy according to ~(\ref{eq1}). The outside endpoints of these edges are exactly all the vertices $a_0,\ldots,a_m$ except $a_j$. By Lemma \ref{lem3.1}, after deleting the used interface vertex from each copy, the remaining graph has a perfect matching. Combining these perfect matchings with the chosen interface edges gives the required matching.

	Finally, if we specify an edge from $B_i$ to $a_{i-1}$, we can take $j=i$. If we specify an edge from $B_i$ to $a_i$, we can take $j=i-1$.

	Now suppose that we specify an edge $xy$ inside $B_i$. Since $P$ is an independent set with at least two vertices, we can choose $p\in P$ such that $p\notin\{x,y\}$. By Lemma \ref{lem3.1}, $B_i-p$ has a perfect matching containing $xy$. First, choose an outside edge incident with $p$. Then choose $j$ according to its outside endpoint. The remaining copies can be matched independently. In this way, we obtain a matching containing the specified edge.

\end{proof}
\subsection{Construction of the final graphs satisfying the assumptions of Conjecture~\ref{conj1.1}}
In $T$, let $h_j$ denote the difference between $r$ and the degree of vertex $a_j$. By construction, we have
\begin{equation}\label{eq:hj}
	h_j=\begin{cases}
		r-1, & j=0,\\
		r-s+1, & j=m,\\
		r-s, & 0<j<m.
	\end{cases}
\end{equation}
All these numbers are positive integers. Let
\begin{equation*}
	W=\sum_{j=0}^{m}h_j.
\end{equation*}
Expanding the sum, we get
\begin{equation*}
	W=r+(r-s)m.
\end{equation*}
Let $I=\mathbb{Z}/W\mathbb{Z}$ be the set of residue classes modulo $W$. Divide $I$ into pairwise disjoint sets
\begin{equation*}
	I_0,I_1,\ldots,I_m,
\end{equation*}
such that
\begin{equation*}
	|I_j|=h_j,\qquad 0\leq j\leq m.
\end{equation*}
Such a partition exists by the definition of $W$.

For each $1\leq i\leq m$, take two sets of $W$ vertices
\begin{equation*}
	X_i=\{x_{i,u}:u\in I\},\qquad Y_i=\{y_{i,u}:u\in I\}.
\end{equation*}
All these vertex sets are pairwise disjoint. We call $X_i\cup Y_i$ the $i$-th layer.

First, add the edges inside each layer:
\begin{equation*}
	x_{i,u}y_{i,u}\qquad (1\leq i\leq m,\ u\in I).
\end{equation*}
Next, add edges between two consecutive layers:
\begin{equation}\label{eq3}
	\begin{aligned}
		&y_{i,u}x_{i+1,u+t}
		&& (1\leq i<m,\ u\in I,\ 0\leq t<d),\\
		&x_{i,u}y_{i-1,u-t}
		&& (1<i\leq m,\ u\in I,\ 0\leq t<d).
	\end{aligned}
\end{equation}
Both lines describe the same edges, one from each end. All subscripts $u+t$ and $u-t$ are taken modulo $W$.

Finally, take $d$ copies of $T$ on each side of the middle layers. All these copies are disjoint from the middle layers. For each copy on the left, if $u\in I_j$, join its vertex $a_j$ to $x_{1,u}$. For each copy on the right, if $u\in I_j$, join its vertex $a_j$ to $y_{m,u}$.

After adding all these edges, denote the resulting graph by $G_m$. For each $u\in I$, the vertex $x_{1,u}$ has exactly one neighbor in each left end copy of $T$, and the vertex $y_{m,u}$ has exactly one neighbor in each right end copy of $T$.
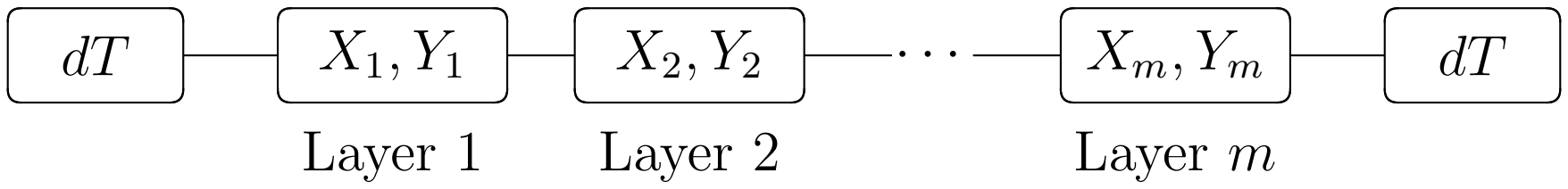
\begin{figure}[H]
	\centering
	\setlength{\unitlength}{1mm}
	\linethickness{0.4pt}

	\newcommand{\layerboxnode}[2]{%
		\put(0,-2.5){\line(0,1){5}}
		\qbezier(0,2.5)(0,3.5)(1,3.5)
		\qbezier(0,-2.5)(0,-3.5)(1,-3.5)
		\put(1,3.5){\line(1,0){#1}}
		\put(1,-3.5){\line(1,0){#1}}
		\put(#1,0){%
			\put(2,-2.5){\line(0,1){5}}
			\qbezier(1,3.5)(2,3.5)(2,2.5)
			\qbezier(1,-3.5)(2,-3.5)(2,-2.5)%
		}%
		\put(1,0){\makebox(#1,0){$#2$}}%
	}

	\begin{picture}(115,14)(-6.5,-10)
		\put(-6.5,0){\layerboxnode{11}{dT}}
		\put(13.5,0){\layerboxnode{15}{X_1,Y_1}}
		\put(35.5,0){\layerboxnode{15}{X_2,Y_2}}
		\put(62,0){\makebox(0,0){$\cdots$}}
		\put(71.5,0){\layerboxnode{15}{X_m,Y_m}}
		\put(95.5,0){\layerboxnode{11}{dT}}

		\put(6.5,0){\line(1,0){7}}
		\put(30.5,0){\line(1,0){5}}
		\put(52.5,0){\line(1,0){6.5}}
		\put(65,0){\line(1,0){6.5}}
		\put(88.5,0){\line(1,0){7}}

		\put(22,-7.5){\makebox(0,0){Layer 1}}
		\put(44,-7.5){\makebox(0,0){Layer 2}}
		\put(80,-7.5){\makebox(0,0){Layer $m$}}
	\end{picture}

	\caption{A schematic view of the layers. The two end boxes each represent $d$ copies of $T$.}
	\label{fig:layers}
\end{figure}
We will show step by step that the constructed graph satisfies the required structural conditions. We first prove that it is $r$-regular and connected.
\begin{lemma}\label{lem3.3}
	The graph $G_m$ is a connected, simple, $r$-regular graph.
\end{lemma}

\begin{proof}
	First, consider the interface vertices of each copy of $B$. Each of them has degree $r-1$ in $B$. When constructing $T$, one edge is added to each interface vertex, so its degree becomes $r$. The degrees of all other vertices remain $r$.

	Now consider any vertex $a_j$. The number of new edges incident with $a_j$ is $|I_j|=h_j$. Therefore, its degree in $G_m$ is
	\begin{equation*}
		d_{G_m}(a_j)=d_T(a_j)+h_j=r.
	\end{equation*}
	Thus, all vertices in the end copies have degree $r$.

	For the vertices in the middle layers, each vertex has exactly one edge within its own layer. By~\eqref{eq3}, each vertex with neighbors in an adjacent layer has exactly $d$ neighbors in that layer since
	\begin{equation*}
		W=r+(r-s)m>d.
	\end{equation*}
	If the vertex is in the leftmost $X_1$ or the rightmost $Y_m$, it has one edge to each of the $d$ end copies. Therefore, the degree of every vertex in the middle layers is
	\begin{equation*}
		1+d=r.
	\end{equation*}
	The vertex sets of all copies and layers are pairwise disjoint. The edges inside a layer and the edges between two layers are of different types. The edges joining the end copies to the middle layers are also different types. Since different values of $t$ give different subscripts, there are no loops or multiple edges in $G_m$. Thus, $G_m$ is simple.

	Each left end copy is connected and is adjacent to every vertex in $X_1$. The edges inside each layer join $x_{i,u}$ and $y_{i,u}$. By using the edges with $t=0$ between consecutive layers, we can move from layer $i$ to layer $i+1$ with the same subscript. Hence, by induction, every vertex in the middle layers can be reached from the left end copies. Each right end copy is connected and is adjacent to the last layer. Therefore, the whole graph $G_m$ is connected.

\end{proof}
Before proving that the graph is matching-covered, we first prove the following lemma.
\begin{lemma}\label{lem3.4}
	For any perfect matching $M$ of $G_m$, exactly $d$ edges between each pair of consecutive layers belong to $M$, and exactly $W-d$ edges inside each layer belong to $M$.
\end{lemma}

\begin{proof}
	Define
	\begin{equation*}
		S_i=\{u\in I:x_{i,u}y_{i,u}\notin M\}.
	\end{equation*}
	By the definition of the edges inside each layer, if $u\notin S_i$, then the vertices $x_{i,u}$ and $y_{i,u}$ are already matched to each other by an edge inside the layer. If $u\in S_i$, then $x_{i,u}$ and $y_{i,u}$ must each be matched to a vertex outside this layer.
	The only neighbors of vertices of $X_1$ outside the first layer are in the left end copies. By Lemma \ref{lem3.2}, each left end copy has exactly one matching edge joining it to the outside. Therefore, exactly $d$ vertices of $X_1$ are matched to the left end copies. Hence,
	\begin{equation*}
		|S_1|=d.
	\end{equation*}
	When $i<m$, each vertex $y_{i,u}$ with $u\in S_i$ can only be matched to a vertex in $X_{i+1}$. Since the edges in $M$ have no common endpoints, these matching edges use different vertices of $X_{i+1}$.

	On the other hand, every vertex in $X_{i+1}$ that is not covered by an edge inside its layer can only be matched to a vertex in $Y_i$. These vertices correspond exactly to the elements of $S_{i+1}$. Therefore,
	\begin{equation*}
		|S_{i+1}|=|S_i|.
	\end{equation*}
	By induction, we obtain
	\begin{equation*}
		|S_i|=d,\qquad 1\leq i\leq m.
	\end{equation*}
	Thus, each layer has $W-d$ matching edges inside it, and there are $d$ matching edges between every two consecutive layers. When $m=1$, there are no edges between consecutive layers, but the result for the edges inside the layer still holds.
	\end{proof}
Finally, we prove that the constructed graph is matching-covered.
\begin{lemma}\label{lem3.5}
	Every edge of $G_m$ belongs to some perfect matching.
\end{lemma}

\begin{proof}
	We first construct a family of perfect matchings. Choose any $d$-element subset $S_1$ of $I$. For each $1\leq i<m$, choose
	\begin{equation*}
		t_i\in\{0,1,\ldots,d-1\}.
	\end{equation*}
	Define the sets $S_i$ recursively by
	\begin{equation*}
		S_{i+1}=\{u+t_i:u\in S_i\}.
	\end{equation*}
	Since adding a fixed element is a bijection on $I$, every $S_i$ has $d$ elements.

	In each layer, choose all edges of the form
	\begin{equation*}
		\{x_{i,u}y_{i,u}:1\leq i\leq m,\ u\in I\setminus S_i\}.
	\end{equation*}
	Between two consecutive layers, choose the edges
	\begin{equation*}
		\{y_{i,u}x_{i+1,u+t_i}:1\leq i<m,\ u\in S_i\}.
	\end{equation*}
	All these edges belong to $G_m$. The translation gives a bijection from $S_i$ to $S_{i+1}$. Thus, the chosen edges between two consecutive layers have no common endpoints. Their endpoints also do not conflict with the chosen edges inside each layer.

	At this point, the uncovered vertices in the middle part are
	\begin{equation*}
		\{x_{1,u}:u\in S_1\}
	\end{equation*}
	and
	\begin{equation*}
		\{y_{m,u}:u\in S_m\}.
	\end{equation*}
	Pair the $d$ copies of $T$ on the left with the $d$ vertices indexed by $S_1$ in any one-to-one way. Do the same for the $d$ copies of $T$ on the right and the vertices indexed by $S_m$. For each copy, choose its connecting edge to the corresponding vertex. By Lemma \ref{lem3.2}, the remaining vertices in each copy can be covered by a matching, leaving only the endpoint of the chosen connecting edge uncovered. Since different copies are disjoint, every vertex is covered exactly once.

	We now show that every specified edge can be included in one of the matchings constructed above.

	Suppose first that the specified edge is an edge inside a layer, namely $x_{i,u}y_{i,u}$. Choose a $d$-element subset $S_1$ of $I$ such that $u\notin S_1$, and set all $t_i=0$. Since $W>d$, such a set $S_1$ exists. Then $S_i=S_1$ for every $i$, so the specified edge is chosen.

	Suppose next that the specified edge is an edge between two layers, namely
	\begin{equation*}
		y_{i,u}x_{i+1,u+t}.
	\end{equation*}
	Choose a $d$-element subset $S_1$ of $I$ containing $u$, set $t_i=t$, and set all other shifts to zero. Then $u\in S_i$, so the specified edge is chosen.

	Suppose that the specified edge joins an end copy to the middle layers, and let $u_0$ be its index. Choose $S_1$ containing $u_0$ and set all shifts to zero. At that end, match the specified copy to the vertex with index $u_0$. Then match the remaining copies to the remaining indices in any one-to-one way. The previous construction gives the required matching.

	Finally, suppose that the specified edge lies inside an end copy. By Lemma \ref{lem3.2}, this copy has a matching containing the specified edge and leaving exactly one vertex $a_j$ uncovered. Since $h_j>0$, we can choose $u\in I_j$. Choose $S_1$ containing $u$ and set all shifts to zero. Match this copy to the vertex with index $u$. In this way, we can use the edge joining the copy to the middle layers and keep the matching already chosen inside the copy.

	These cases cover all edges of $G_m$. Hence, the lemma is proved.
\end{proof}

\section[Asymptotic bounds on the number of perfect matchings]{Asymptotic bounds on the number of perfect matchings}\label{sec:bounds}

\noindent

We now estimate the number of perfect matchings of $G_m$. The following lemma gives both a lower bound and an upper bound.
\begin{lemma}\label{lem4.1}
	Let
	\begin{equation*}
		b_r=\max_{u\in P}M(B-u).
	\end{equation*}
	Then
	\begin{equation*}
		M(G_m)\geq d^{m-1},
	\end{equation*}
	and
	\begin{equation*}
		M(G_m)\leq W^d d^{d(m-1)}d!\big((s-1)b_r\big)^{2dm}.
	\end{equation*}
	Here $B$ is the auxiliary graph used to construct $T$.
\end{lemma}
\begin{proof}
	We first prove the lower bound. Fix a $d$-element set $S_1$ and use the construction in Lemma~\ref{lem3.5}. Each $t_i$ can be chosen independently in $d$ ways. For each choice of the shifts, choose a matching of the end copies as described above. In this way, we obtain a perfect matching.

	Suppose that two sets of shifts are different, and let $i$ be the first position where they differ. Before this position, the shifts are the same, so the two constructions have the same $S_i$. Choose any $u\in S_i$. The two perfect matchings use the edges
	\begin{equation*}
		y_{i,u}x_{i+1,u+t_i}
	\end{equation*}
	and
	\begin{equation*}
		y_{i,u}x_{i+1,u+t_i'}.
	\end{equation*}
	Since $t_i\neq t_i'$, both belong to $\{0,\ldots,d-1\}$, and $W>d$, the two edges have different endpoints. Thus, the two perfect matchings are different. There are $d^{m-1}$ choices of the shifts. Therefore, we obtain the lower bound.

	We now prove the upper bound. Let $M$ be any perfect matching of $G_m$. We first choose the connecting edges on the left. Each left end copy has $W$ possible connecting edges, and there are $d$ such copies. Therefore, the number of choices is at most
	\begin{equation*}
		W^d.
	\end{equation*}
	Here, we also count some invalid choices in which several edges are joined to the same middle vertex.

	After choosing the left connecting edges, the set $S_1$ is determined. By the definition of $S_1$, all matching edges inside the first layer are then determined. For each $i<m$, exactly $d$ vertices $y_{i,u}$ need to be matched to the next layer. Each of these vertices has $d$ neighbors in the next layer. Thus, the number of ways to choose these edges is at most
	\begin{equation*}
		d^d.
	\end{equation*}
	Each valid choice determines $S_{i+1}$. After making these choices for all $m-1$ pairs of consecutive layers, all edges between layers and all matching edges inside the layers are determined. Therefore, the total number of choices is at most
	\begin{equation*}
		d^{d(m-1)}.
	\end{equation*}
	Finally, the right end copies must be matched to the $d$ indices in $S_m$. There are also $d$ copies on the right, and each copy has exactly one connecting edge for each index. Therefore, the number of choices for the right connecting edges is at most
	\begin{equation*}
		d!.
	\end{equation*}
	We now count the choices inside the end copies. After all connecting edges have been chosen, the vertex $a_j$ left uncovered in each copy of $T$ is already determined. By Lemma~\ref{lem3.2}, it is also determined whether $B_i$ is matched to $a_{i-1}$ or $a_i$ for each $i$. If there is only one interface edge in this direction, there is no extra choice. If there are $s-1$ interface edges in this direction, there are at most $s-1$ choices. After choosing the interface edge, by the definition of $b_r$, the number of perfect matchings inside $B_i$ is at most $b_r$.

	There are $2d$ copies of $T$ at the two ends, and each copy contains $m$ copies of $B$. Therefore, the total number of choices inside all these copies is at most
	\begin{equation*}
		\big((s-1)b_r\big)^{2dm}.
	\end{equation*}
	Multiplying the upper bounds for all steps, we obtain
	\begin{equation*}
		M(G_m)\leq W^d d^{d(m-1)}d!\big((s-1)b_r\big)^{2dm}.
	\end{equation*}
	Every perfect matching corresponds to a sequence of choices in the steps above. Therefore, the product gives an upper bound for the total number of perfect matchings. This completes the proof.
\end{proof}
By Lemma~\ref{lem4.1} and the order of $G_m$, we are now ready to prove Theorem~\ref{Th1.2}.
\begin{proof}(Proof of Theorem \ref{Th1.2}:)
	By Lemmas \ref{lem3.3} and \ref{lem3.5}, $G_m$ is a connected, $r$-regular, simple, matching-covered graph.

	The number of vertices in each copy of $T$ is
\begin{equation*}
	\begin{aligned}
		|V(T)|
		&=(m+1)+m(r+s-1)\\
		&=m(r+s)+1.
	\end{aligned}
\end{equation*}
	There are $2mW$ vertices in the middle layers and $2d$ copies of $T$ at the two ends. Therefore,
	\begin{equation*}
		|V(G_m)|=2mW+2d(m(r+s)+1).
	\end{equation*}
	Substituting $W=r+(r-s)m$, we get
	\begin{equation*}
		|V(G_m)|=2(r-s)m^2+O_r(m).
	\end{equation*}
	Since $r-s\geq 2$, we have
	\begin{equation*}
		|V(G_m)|=\Theta_r(m^2).
	\end{equation*}
	Combining this with the bounds on $M(G_m)$, we obtain
	\begin{equation*}
		\log M(G_m)=\Theta_r(\sqrt{|V(G_m)|}),
		\qquad
		M(G_m)=\exp\!\left(\Theta_r(\sqrt{|V(G_m)|})\right).
	\end{equation*}
\end{proof}

\section{Determining the correct order of growth}\label{sec:growth}

\noindent

The graphs $G_m$ give an upper bound only for the orders $|V(G_m)|$. To cover the gaps between these orders, we join $G_m$ to a smaller graph. We first show that the resulting graph is still matching-covered.

\begin{lemma}\label{lem:join}
Let $r\geq 3$ and let $G_i\in\mathcal{G}_r(n_i)$ for $i=1,2$. Then there is a graph $H\in\mathcal{G}_r(n_1+n_2)$ such that $M(H)\leq M(G_1)M(G_2)$.
\end{lemma}
\begin{proof}
First, every $r$-regular matching-covered graph with $r\geq 3$ is bridgeless. In fact, if a bridge belongs to a perfect matching, then both components left after deleting the bridge have odd order. By Lemma~\ref{lem2.2}, every perfect matching must use this bridge. Thus no other edge at either end of the bridge belongs to a perfect matching, a contradiction.

Take disjoint copies of $G_1$ and $G_2$. Delete an edge $ab$ of $G_1$ and an edge $uv$ of $G_2$, and add $au$ and $bv$. The resulting graph $H$ is simple and $r$-regular. It is connected since neither deleted edge is a bridge.

By Lemma~\ref{lem2.2}, a perfect matching of $H$ uses both new edges or neither of them. In the first case, replace the two new edges by $ab$ and $uv$. In the second case, keep the matching unchanged. We get a pair of perfect matchings, one in each graph. This gives a one-to-one correspondence with the pairs that either use both deleted edges or avoid both of them. Hence $M(H)\leq M(G_1)M(G_2)$.

In each graph there is a perfect matching containing the deleted edge and one avoiding it. To avoid the deleted edge, take a perfect matching containing another edge at the same vertex. Thus we can cover the new edges. To cover any old edge of $H$, take a perfect matching containing it in its own graph and choose a perfect matching of the same type in the other graph. Hence $H$ is matching-covered.
\end{proof}

We next construct the smaller graph. We need one for each even order $R\geq 2r$.

\begin{lemma}\label{lem:fill}
For every even integer $R\geq 2r$ and $r\geq 3$, there is a graph $J_R\in\mathcal{G}_r(R)$ with $M(J_R)\leq r^{R/2}$.
\end{lemma}
\begin{proof}
Take two sets of $R/2$ vertices each. Label the vertices in each set by $0,1,\ldots,R/2-1$. Join vertex $i$ in the first set to vertex $i+t$ in the second set for $0\leq t<r$, where the labels are taken modulo $R/2$. The resulting graph $J_R$ is simple and $r$-regular. Each fixed value of $t$ gives a perfect matching. The matchings for $t=0$ and $t=1$ form a cycle through all the vertices. Thus $J_R$ is connected and matching-covered. Each vertex in the first set has at most $r$ choices for its partner, so $M(J_R)\leq r^{R/2}$.
\end{proof}

\begin{pro}\label{prop:upper}
For each fixed integer $r\geq 4$, there is a constant $C_r>0$ such that $\log f_r(n)\leq C_r\sqrt n$ for every sufficiently large even integer $n$.
\end{pro}
\begin{proof}
Fix $r\geq 4$. By the proof of Theorem~\ref{Th1.2}, the order of $G_m$ is
\begin{equation*}
N_m=2m\big(r+(r-s)m\big)+2d\big(m(r+s)+1\big).
\end{equation*}
For even $n\geq N_1+2r$, choose the largest positive integer $m$ for which $N_m\leq n-2r$. Put $R=n-N_m$. Then $R$ is even and
\begin{equation*}
2r\leq R<2r+N_{m+1}-N_m
 =4r+2(r-s)(2m+1)+2d(r+s).
\end{equation*}
Since $N_m\leq n-2r<N_{m+1}$ and $N_m=\Theta_r(m^2)$, we have $m=\Theta_r(\sqrt n)$ and $R=O_r(\sqrt n)$. By Lemma~\ref{lem:fill}, there is a graph $J_R\in\mathcal{G}_r(R)$ with at most $r^{R/2}$ perfect matchings. Apply Lemma~\ref{lem:join} to $G_m$ and $J_R$. The resulting graph has order $n$. Hence
\begin{equation*}
\log f_r(n)\leq\log M(G_m)+\frac{R}{2}\log r=O_r(\sqrt n).
\end{equation*}
\end{proof}

We now turn to the lower bound. We first relate $M(G)$ to $\tau_f(G)$. We then use small odd cuts to bound $\tau_f(G)$ in terms of $M(G)$.

Let $G$ be matching-covered and write $\tau=\tau_f(G)$. Divide the weights of a minimum fractional cover by $\tau$. This gives a feasible vector with every entry at least $1/\tau$. Conversely, if $x=\sum_N p_N I_N$ and $\alpha=\min_e x_e>0$, then $p_N/\alpha$ gives a fractional cover of total weight $1/\alpha$. Hence
\begin{equation}\label{eq:cover}
 \frac{1}{\tau}=\max_{x\in\mathcal{P}(G)}\min_{e\in E}x_e.
\end{equation}

We need to know how many independent directions we can move in while staying in the perfect matching polytope. The next lemma gives a lower bound in terms of the number of positive entries.

\begin{lemma}\label{lem:dimension}
Let $G$ be a loopless graph of even order $n\geq 2$, possibly with parallel edges. If $y\in\mathcal{P}(G)$ has $\sigma$ positive entries, then
\begin{equation*}
\dim U(y)\geq \sigma-3n/2+2.
\end{equation*}
\end{lemma}
\begin{proof}
If $y_e=0$, then $u_e=0$ for all $u\in U(y)$. Also, no matching of positive probability can contain $e$. We may therefore delete all edges of weight zero without changing the dimension. We now have $\sigma$ edges.

We use induction on $n$. For $n=2$, the weights on the parallel edges sum to one, so the dimension is $\sigma-1$. Let $n\geq 4$. If there is no nontrivial $y$-tight cut, only the $n$ vertex equations can restrict the directions. Thus $\dim U(y)\geq\sigma-n\geq\sigma-3n/2+2$.

Otherwise, take a nontrivial $y$-tight cut $C$. Contract each shore in turn to a single vertex to obtain $G_1$ and $G_2$. Delete loops and keep the labels of the cut edges. Each matching with positive probability meets $C$ once, so it gives a perfect matching in each graph. Let $y_i$ be the resulting feasible vector on $G_i$. Put $n_i=|V(G_i)|$, $p_i=|E(G_i)|$ and $k=|C|$. Both $n_i$ are even. Also $n_i<n$, $n_1+n_2=n+2$ and $p_1+p_2=\sigma+k$.

Take $u_i\in U(y_i)$. The degree equation at the contracted vertex gives $u_i(C)=0$. Thus making the two directions agree on $C$ requires at most $k-1$ independent equations. Each such pair gives a direction in $U(y)$. To see this, fix a small $t>0$ and choose the same sign on both sides. Then the vectors $y_i\pm tu_i$ agree on $C$. Choose a cut edge with these common probabilities. On each side choose a perfect matching from a distribution giving $y_i\pm tu_i$, conditional on using this edge. Joining the two matchings along the chosen edge gives the required vector on $G$. The direction on $G$ determines both $u_i$. Hence
\begin{equation*}
\dim U(y)\geq\sum_{i=1}^2(p_i-3n_i/2+2)-(k-1)=\sigma-3n/2+2.\qedhere
\end{equation*}
\end{proof}

We now use a positive feasible vector to bound $M(G)$ from below. We use Lemma~\ref{lem:dimension} and the first two derivatives of a suitable function.

\begin{lemma}\label{lem:count}
Let $G$ have even order $n\geq 2$ and let $\eta=p-3n/2+2>0$. If $x\in\mathcal{P}(G)$ and $x_e>0$ for every edge $e$, put $B_x=\sum_{e\in E}(1/x_e-1)$. Then
\begin{equation*}
\log M(G)\geq\frac{(\sqrt{B_x}-\sqrt{B_x-\eta})^2}{2}\geq\frac{\eta^2}{8B_x}.
\end{equation*}
\end{lemma}
\begin{proof}
Since $\eta>0$, we have $p\geq n$ and $\eta\leq p-1$. Also $\sum_e x_e=n/2$. The Cauchy--Schwarz inequality gives $B_x\geq 2p^2/n-p\geq p>\eta$.

For $N\in\mathcal{M}(G)$ and $y\in\mathcal{P}(G)$, put
\begin{equation*}
v_e(N)=\frac{I_N(e)-x_e}{x_e},\qquad z_e=\frac{y_e-x_e}{x_e}.
\end{equation*}
Let $K$ be the set of all such $z$. It is the convex hull of the vectors $v(N)$ and contains $0$. Each $v_e(N)$ is either $-1$ or $1/x_e-1$. Thus
\begin{equation*}
v_e(N)^2=(1/x_e-1)+(1/x_e-2)v_e(N).
\end{equation*}
Set $A(z)=B_x+\sum_e(1/x_e-2)z_e$. Then $A(v(N))=\|v(N)\|^2$. Since $A$ is affine, $A(z)\geq 0$ on $K$.

Fix $0<a<1/2$ and put $\lambda=a/(1-2a)$. For $\epsilon>0$, $z\in K$ and $w\in\mathbb{R}^E$, let
\begin{equation*}
\Phi(z,w)=\log\sum_{N\in\mathcal{M}(G)}\exp\big(w\cdot(v(N)-z)\big)
 +a\|z\|^2+2a\lambda A(z)+\epsilon\|w\|^2.
\end{equation*}
Since $z$ is a convex combination of the $v(N)$, at least one of the numbers $w\cdot(v(N)-z)$ is nonnegative. Thus the logarithm is nonnegative and $\Phi(z,w)\geq\epsilon\|w\|^2$. Since $K$ is compact, $\Phi$ has a minimum. At a minimum point $(z,w)$ we have
\begin{equation}\label{eq:min}
 \epsilon\|w\|^2\leq\Phi(z,w)\leq\Phi(0,0)=\log M(G)+2a\lambda B_x=:C_0.
\end{equation}

Give each matching $N$ probability $P_N=\exp(w\cdot v(N))/\sum_{N'}\exp(w\cdot v(N'))$. Write $\mathbb{E}$ for the average with these probabilities, $v=v(N)$ and $\bar v=\mathbb{E}v$. Differentiating with respect to $w$ gives $\bar v-z+2\epsilon w=0$. By~\eqref{eq:min},
\begin{equation*}
\|\bar v-z\|\leq 2\sqrt{C_0\epsilon}.
\end{equation*}

Let $y$ be the vector that gives $z$, and let $k$ be the number of zero entries of $y$. The change from $y$ to $z$ has an invertible linear part. By Lemma~\ref{lem:dimension}, the space of directions in which we can move both ways from $z$ in $K$ has dimension $\ell\geq\eta-k$. For a unit vector $u$ in this space, put $z(t)=z+tu$ and $w(t)=w+2atu$. Then
\begin{equation*}
w(t)\cdot(v-z(t))=w\cdot(v-z)+t\big(2a u\cdot(v-z)-w\cdot u\big)-2at^2.
\end{equation*}
For any numbers $b_N$, the second derivative of $\log\sum_N P_N\exp(tb_N)$ at zero is $\mathbb{E}(b_N^2)-(\mathbb{E}b_N)^2$. Applying this identity to the coefficient of $t$ above and using the minimum property, we get
\begin{equation*}
0\leq\left.\frac{d^2}{dt^2}\Phi(z(t),w(t))\right|_{t=0}
 =4a^2\mathbb{E}\big[(u\cdot(v-\bar v))^2\big]-2a+8\epsilon a^2.
\end{equation*}
Sum over an orthonormal basis of the direction space. The sum of the squared projections of a vector is at most its squared length. Since $\ell\leq p$, we get
\begin{equation*}
\eta-k\leq\ell\leq 2a\mathbb{E}\|v-\bar v\|^2+4\epsilon ap
 =2a\big(A(\bar v)-\|\bar v\|^2\big)+4\epsilon ap.
\end{equation*}
This also holds when $\ell=0$. Both $z$ and $\bar v$ lie in the fixed compact set $K$, and their distance tends to zero as $\epsilon$ tends to zero. Thus we can replace $\bar v$ by $z$ on the right with an error of $o(1)$. Each zero entry of $y$ gives an entry $-1$ of $z$, so $k\leq\|z\|^2$. It follows that
\begin{equation*}
\eta\leq(1-2a)\|z\|^2+2a A(z)+o(1).
\end{equation*}
Multiply by $\lambda$ and use $\lambda(1-2a)=a$. By~\eqref{eq:min}, $\lambda\eta\leq\log M(G)+2a\lambda B_x+o(1)$. Letting $\epsilon$ tend to zero gives
\begin{equation*}
\log M(G)\geq\frac{a\eta-2a^2 B_x}{1-2a}.
\end{equation*}
Take $a=(1-\sqrt{1-\eta/B_x})/2$. Then $\eta=4a(1-a)B_x$ and the last bound equals $2a^2 B_x$. This gives the first inequality. The second follows from $\sqrt{B_x}-\sqrt{B_x-\eta}=\eta/(\sqrt{B_x}+\sqrt{B_x-\eta})$.
\end{proof}

For an $r$-regular matching-covered graph, we can choose $x$ by~\eqref{eq:cover}. Then $B_x\leq p(\tau-1)$. We now bound $\tau$ by using a family of odd cuts.

\begin{lemma}\label{lem:dual}
Let $G$ be matching-covered. Choose $x\in\mathcal{P}(G)$ with $\min_e x_e=1/\tau$. There are edge weights $c_e\geq 0$, real vertex weights $y_v$ and odd cut weights $z_C\geq 0$ such that
\begin{equation}\label{eq:dual}
 \sum_e c_e=\tau,\qquad \sum_v y_v-\sum_C z_C=1,\qquad
 c_{uv}=y_u+y_v-\sum_{C\ni uv}z_C.
\end{equation}
All cuts of positive weight are nontrivial and $x$-tight, and no two of them cross.
\end{lemma}
\begin{proof}
By Lemma~\ref{lem:edmonds} and~\eqref{eq:cover}, $\tau$ is the minimum of $t$ over real $t$ and $h\in\mathbb{R}^E$ subject to
\begin{equation*}
h_e\geq 1\quad(e\in E),\qquad h(\delta_G(v))=t\quad(v\in V),\qquad h(C)\geq t
\end{equation*}
for all nontrivial odd cuts $C$. Indeed, the vertex equations give $t>0$, so $h/t$ is feasible. Conversely, $h=\tau x$ and $t=\tau$ satisfy these conditions.

The dual problem is to maximize $\sum_e c_e$ over $c_e,z_C\geq 0$ and real $y_v$, subject to the last two equalities in~\eqref{eq:dual}. To see the signs, subtract $\sum_e c_e(h_e-1)$ and $\sum_C z_C(h(C)-t)$ from $t$, and add $\sum_v y_v(h(\delta_G(v))-t)$. The coefficients of $h_e$ and $t$ vanish exactly under these two equalities. By the duality theorem of linear programming~\cite{Schrijver1986}, the maximum is $\tau$. For an optimal solution, substituting $h=\tau x$ gives
\begin{equation*}
0=\sum_e c_e(\tau x_e-1)+\tau\sum_C z_C(x(C)-1).
\end{equation*}
All terms are nonnegative. Hence $z_C>0$ implies $x(C)=1$.

Fix $c$ and choose a representation that minimizes $\sum_C z_C g(C)$, where $g(\delta_G(S))=|S|(n-|S|)$. The minimum exists since this is a feasible linear program with objective bounded below. Suppose that two positive cuts $\delta_G(A)$ and $\delta_G(B)$ cross. By replacing $B$ by its complement if needed, we may assume that $|A\cap B|$ is odd. Then $|A\cup B|$ is also odd. Counting each edge gives
\begin{equation*}
I_{\delta_G(A)}+I_{\delta_G(B)}
 =I_{\delta_G(A\cap B)}+I_{\delta_G(A\cup B)}
   +2I_{E_G(A\setminus B,B\setminus A)}.
\end{equation*}
Taking the inner product with $x$, we see that both new cuts are $x$-tight. Since every $x_e$ is positive, there are no edges between $A\setminus B$ and $B\setminus A$.

Let $\epsilon$ be the smaller of the two original weights. Subtract $\epsilon$ from each and add $\epsilon$ to the weight of each new cut. If a new cut has a single vertex $v$ on one shore, subtract $\epsilon$ from $y_v$ instead of giving weight to that cut. This preserves~\eqref{eq:dual}. The sum we minimized decreases by at least $2\epsilon|A\setminus B|\,|B\setminus A|>0$, a contradiction.
\end{proof}

The cuts in Lemma~\ref{lem:dual} do not cross. This allows us to arrange them in a tree. We use this tree to bound the weight of each cut.

\begin{lemma}\label{lem:weights}
Let $G\in\mathcal{G}_r(n)$ with $r\geq 4$. We can choose the weights in Lemma~\ref{lem:dual} so that $z_C\leq 3$ for every cut $C$. If $q$ is the number of small odd cuts of positive weight in this choice, then
\begin{equation*}
\tau\leq r+3(r-s)q.
\end{equation*}
\end{lemma}
\begin{proof}
Among the choices in Lemma~\ref{lem:dual}, take one with as few positive cut weights as possible. Fix a distribution on perfect matchings giving $x$. Each edge belongs to a matching of positive probability since $x_e>0$. Every such matching meets each positive cut exactly once. Here and below a positive cut means a cut of positive weight.

Suppose first that there is a positive cut. Fix a vertex $o$. For each positive cut take the shore not containing $o$. Any two of these sets are disjoint or one contains the other. Add $V$ as a root and join each other set to the smallest set that properly contains it. This gives a tree $\mathcal{T}_0$. The region of a node is its set with all its children's sets removed. The regions partition $V$, and some may be empty. Removing a tree edge divides the regions into two groups whose unions are the two shores of its cut.

Fix a node $t$. Keep the vertices of its region. Take a component of $\mathcal{T}_0-t$. Let $R$ be the union of its regions and contract $R$ to one vertex. Do this for each component. Delete loops and keep parallel edges. Denote the resulting graph by $H_t$. Each matching of positive probability gives a perfect matching of $H_t$ since it meets each $\delta_G(R)$ once. Each edge of $H_t$ occurs in one of these matchings. Also $H_t$ is connected. Hence it is matching-covered.

We claim that $H_t$ is not bipartite. Otherwise its two parts have equal size. Give the vertices in one part sign $+1$ and those in the other sign $-1$. Choose the signs so that some contracted vertex has sign $+1$. For each retained vertex $v$, add its sign times $\epsilon$ to $y_v$. For each contracted vertex $R$, subtract its sign times $\epsilon$ from $z_{\delta_G(R)}$. These changes preserve the second equality in~\eqref{eq:dual} since the two parts have equal size. They preserve the last equality since each edge of $H_t$ joins opposite signs and edges inside a contracted set are unchanged. Take $\epsilon$ to be the smallest cut weight at a contracted vertex of sign $+1$. This leaves fewer positive cuts, a contradiction.

View the tree from $t$. For every tree edge, let $S$ be the shore away from $t$. Assign weight $a_v=y_v$ to each retained vertex of $H_t$. For a contracted vertex $R$, put
\begin{equation*}
a_R=\sum_{v\in R}y_v-\sum_{S\subseteq R}z_{\delta_G(S)},
\end{equation*}
where the sum is over the chosen shores and includes $R$ itself. Each positive cut is counted once, so the sum of all weights in $H_t$ is one by~\eqref{eq:dual}.

Let $U$ and $W$ be the sets represented by two adjacent vertices of $H_t$, using a singleton for a retained vertex. Choose a matching $N$ of positive probability containing an edge between them. This edge is the only edge of $N$ leaving either set. Thus $N$ matches all vertices of $U\cup W$ within this union. Each chosen shore inside $U$ or $W$ has exactly one matching edge leaving it, and that edge lies in $G[U\cup W]$. No other chosen shore separates vertices of this union. Summing~\eqref{eq:dual} over the matching edges in the union gives
\begin{equation*}
a_U+a_W=\sum_{e\in N\cap E(G[U\cup W])}c_e\geq 0.
\end{equation*}

Every nonempty independent set $A$ of $H_t$ has at least $|A|+1$ neighbors. A perfect matching gives at least $|A|$ neighbors. If equality holds, every perfect matching pairs all these neighbors with $A$. Since every edge belongs to a perfect matching, there are no edges among the neighbors or from them to vertices outside $A$ and its neighbors. Connectivity then implies that $H_t$ is bipartite, a contradiction.

If there are negative weights, list their absolute values as $b_1\geq\cdots\geq b_k>0$ and list the positive weights as $p_1\geq p_2\geq\cdots$. The vertices of weights $-b_1,\ldots,-b_i$ are independent. They have at least $i+1$ neighbors, each of weight at least $b_i$. Hence $p_{i+1}\geq b_i$. It follows that $1=\sum_{i\in V(H_t)} a_i\geq p_1\geq b_1$, where the sum is over all vertices of $H_t$. Thus every local weight is at least $-1$.

For a tree edge, consider its two ends in turn. The local weights of the two opposite shores sum to $1-z_C$, since the cut $C$ of this edge is counted twice and every other positive cut once. Therefore $1-z_C\geq-2$. This proves $z_C\leq 3$. If there are no positive cuts, this bound is immediate.

Finally, sum the edge equations in~\eqref{eq:dual} over $E$. Since $G$ is $r$-regular, we obtain
\begin{equation*}
\tau=r\sum_v y_v-\sum_C |C|z_C=r+\sum_C(r-|C|)z_C.
\end{equation*}
By the bridge argument in Lemma~\ref{lem:join}, $G$ has no bridge. For every odd set $S$, $|\delta_G(S)|\equiv r|S|\pmod 2$. Thus every odd cut has at least $s$ edges. Only the $q$ positive small odd cuts can increase the last sum, and each contributes at most $3(r-s)$.
\end{proof}

It remains to bound the number $q$ of positive small odd cuts. We will find disjoint sets of vertices where we can change a perfect matching. To show that a second choice exists in each set, we first study graphs with a unique perfect matching.

\begin{lemma}\label{lem:deficit}
Let $r\geq 4$ and let $F$ be a nonempty simple graph of maximum degree at most $r$ with a unique perfect matching. Then $D(F)\geq 2r-2$. If $|V(F)|\geq 4$, then $D(F)\geq 4r-8$. If $|V(F)|\geq 6$ and $D(F)\leq 4r-8$, then $F$ has a vertex of degree one.
\end{lemma}
\begin{proof}
We use induction on the order of $F$. For two vertices, $F=K_2$ and $D(F)=2r-2$. If $F$ is disconnected, each component has a unique perfect matching. By induction, $D(F)\geq 4r-4$. Now suppose that $F$ is connected and has at least four vertices.

By Lemma~\ref{lem:kotzig}, the matching contains a bridge $u_1u_2$. Delete the edge $u_1u_2$. From the component containing $u_i$, delete $u_i$ and call the remaining graph $F_i$. Each nonempty $F_i$ has a unique perfect matching, since a second choice would give a second perfect matching of $F$. Counting the deleted edges gives
\begin{equation*}
D(F)=2r+2+\sum_{i=1}^2\big(D(F_i)-2d_F(u_i)\big).
\end{equation*}
If $F_i$ is empty, $d_F(u_i)=1$ and its term is $-2$. If $F_i$ has two vertices, then $d_F(u_i)\leq 3$ by simplicity, so the term is at least $2r-8$. If $F_i$ has at least four vertices, the term is at least $4r-8-2r=2r-8$ by induction.

If both graphs are nonempty, we get $D(F)\geq 6r-14>4r-8$. Otherwise, one is empty and $D(F)\geq 2r+2-2+2r-8=4r-8$. In this case one end of the bridge has degree one. This proves all three statements.
\end{proof}

Let $G\in\mathcal{G}_r(n)$ with $r\geq 4$. Use the vector $x$ and the cuts chosen in Lemmas~\ref{lem:dual} and~\ref{lem:weights}. In $\mathcal{T}_0$, contract every edge whose cut has size at least $r$, taking the union of the corresponding regions at each contraction. Denote the resulting tree by $\mathcal{T}$. If there are no positive cuts, take a single node with region $V$. The tree $\mathcal{T}$ has $q$ edges. Indeed, contracting other tree edges leaves the two shores of each remaining cut unchanged. Each edge gives a different small odd cut $C$ of $G$. Fix a perfect matching $N$ of positive probability in the distribution giving $x$. Then
\begin{equation*}
|N\cap C|=1,\qquad |C|\leq r-2,
\end{equation*}
where the second inequality follows from parity.

For $U\subseteq V$, let $F_U$ be the graph obtained from $G[U]$ by deleting the vertices matched by $N$ to vertices outside $U$. If we fix all edges of $N$ outside $E(G[U])$, the number of choices left inside $U$ is $M(F_U)$. We count the empty matching once.

\begin{lemma}\label{lem:leaf}
If $A$ is the region of a leaf of $\mathcal{T}$, then $M(F_A)\geq 2$.
\end{lemma}
\begin{proof}
Exactly one vertex $u$ of $A$ is matched outside $A$. Since $A$ is odd and $|\delta_G(A)|<r$, we have $|A|\geq 3$. Now $d_{G[A]}(u)\leq r-1$. By~\eqref{eq:delete},
\begin{equation*}
D(F_A)=D(G[A]-u)\leq (r-2)-r+2(r-1)=2r-4.
\end{equation*}
The restriction of $N$ gives a perfect matching of $F_A$. By Lemma~\ref{lem:deficit}, it cannot be unique.
\end{proof}

A node of degree two may have two vertices matched outside its region. We consider two adjacent nodes together so that we can also change the matching edge between their regions, if there is one.

\begin{lemma}\label{lem:pair}
If $A$ and $B$ are the regions of two adjacent nodes of degree two in $\mathcal{T}$, then $M(F_{A\cup B})\geq 2$.
\end{lemma}
\begin{proof}
Remove the three tree edges incident with these two nodes. Write $X$ and $Y$ for the unions of the regions in the two outer components, in the order $X,A,B,Y$. The three cuts are
\begin{equation*}
C_1=\delta_G(X),\qquad C_2=\delta_G(X\cup A),\qquad C_3=\delta_G(Y).
\end{equation*}
The set $A$ has even order since $X$ and $X\cup A$ have odd order. It is nonempty since $C_1\neq C_2$. If $|A|=2$, simplicity gives $|\delta_G(A)|\geq 2r-2$, but $|\delta_G(A)|\leq |C_1|+|C_2|\leq 2r-4$. Thus $|A|\geq 4$ and, by the same argument, $|B|\geq 4$.

Suppose that an edge of $N$ joins $X$ to $B\cup Y$. It is the only matching edge in each of $C_1$ and $C_2$. Thus $N$ matches all vertices of $A$ within $A$. Moreover,
\begin{equation*}
D(G[A])=|C_1|+|C_2|-2|E_G(X,B\cup Y)|\leq 2r-6.
\end{equation*}
By Lemma~\ref{lem:deficit}, we can change the matching inside $A$. This proves the result in this case. The same argument applies if an edge of $N$ joins $Y$ to $X\cup A$. Otherwise the three matching edges go from $X$ to $A$, from $A$ to $B$ and from $B$ to $Y$, respectively.

If either $F_A$ or $F_B$ has two perfect matchings, we are done. Suppose that each has a unique perfect matching. Let $u,a\in A$ be matched to $X,B$, respectively, and let $v\in B$ be matched to $Y$. Put $H=G[A]$. Applying~\eqref{eq:delete} twice gives
\begin{equation*}
\begin{aligned}
 D(F_A)&=|\delta_G(A)|-2r+2d_H(u)+2d_H(a)-2|E(H[\{u,a\}])|\\
 &\leq (2r-4)-2r+4(r-1)=4r-8.
 \end{aligned}
\end{equation*}
If $|A|\geq 6$, then $F_A$ has at least four vertices. By Lemma~\ref{lem:deficit}, equality holds throughout. Thus $|\delta_G(A)|=2r-4$ and each of $u,a$ has exactly one edge leaving $A$. If $|A|=4$, then $4r-12\leq |\delta_G(A)|\leq 2r-4$. Hence $r=4$ and $H=K_4$, so the same conclusions hold.

It follows from the formula for $D(G[A])$ above that $|C_1|=|C_2|=r-2$ and $E_G(X,B\cup Y)=\emptyset$. Applying the same argument to $B$ gives $|C_3|=r-2$ and $E_G(Y,X\cup A)=\emptyset$. Also, the only edge from $v$ to a vertex outside $B$ goes to $Y$.

Now put $F=F_{A\cup B}=G[A\cup B]-\{u,v\}$. This time we may change the edge of $N$ between $A$ and $B$. Since $|\delta_G(A\cup B)|\leq 2r-4$, the same calculation gives $D(F)\leq 4r-8$. Also $|V(F)|\geq 6$. If $F$ has a unique perfect matching, Lemma~\ref{lem:deficit} gives a vertex $w$ of degree one in $F$. By symmetry, let $w\in A$.

At most $r-3$ edges join $w$ to $X$, since one of the $r-2$ edges in $C_1$ joins $u$ to $X$. The vertex $w$ has no neighbor in $Y$ and is not adjacent to $v$. Deleting $u$ removes at most one more neighbor. Hence $d_F(w)\geq r-(r-3)-1=2$, a contradiction. Since $N$ gives a perfect matching of $F$, the result follows.
\end{proof}

We now count the leaves and choose disjoint pairs of adjacent nodes of degree two.

\begin{lemma}\label{lem:tree}
With the above notation, $q\leq 4\log_2 M(G)-6$ and
\begin{equation*}
\tau_f(G)\leq 12(r-s)\log_2 M(G).
\end{equation*}
\end{lemma}
\begin{proof}
The $r$ edges at a fixed vertex must be covered by distinct perfect matchings, so $M(G)\geq r\geq 4$. This proves the bound on $q$ when $q=0$. Suppose that $q>0$. Let $b_1,b_2,b_3$ be the numbers of nodes of degree one, degree two and degree at least three in $\mathcal{T}$, respectively. Since $q=b_1+b_2+b_3-1$, summing the degrees gives $b_3\leq b_1-2$.

On each maximal path of nodes of degree two, pair consecutive nodes starting at one end. Let $j$ be the total number of pairs and $h$ the number of unpaired nodes of degree two. Suppress all nodes of degree two. The resulting tree has $b_1+b_3-1$ edges, each of which accounts for at most one unpaired node. Thus $h\leq b_1+b_3-1\leq 2b_1-3$. Since $b_2=2j+h$, we have
\begin{equation*}
q\leq 4b_1+2j-6\leq 4(b_1+j)-6.
\end{equation*}

Take one set for each leaf and each pair. For a leaf, take its region. For a pair, take the union of its two regions. These $b_1+j$ sets are disjoint. Keep every edge of $N$ except those with both ends in the same set. By Lemmas~\ref{lem:leaf} and~\ref{lem:pair}, we can match the remaining vertices in each set in at least two ways. The choices are independent, so $M(G)\geq 2^{b_1+j}$. This proves the bound on $q$.

Finally, by Lemma~\ref{lem:weights} and $r\leq 18(r-s)$, we have
\begin{equation*}
\tau_f(G)\leq r+3(r-s)(4\log_2 M(G)-6)\leq 12(r-s)\log_2 M(G).\qedhere
\end{equation*}
\end{proof}

We combine Lemmas~\ref{lem:count} and~\ref{lem:tree} to remove $\tau_f(G)$ from the bound.

\begin{pro}\label{prop:lower}
Let $r\geq 4$ and $G\in\mathcal{G}_r(n)$. Then
\begin{equation*}
\log M(G)\geq\frac{(r-3)\sqrt{\log 2}}{8\sqrt{3r(r-s)}}\sqrt n.
\end{equation*}
\end{pro}
\begin{proof}
Write $L=\log M(G)$ and $\tau=\tau_f(G)$. Choose $x$ as in~\eqref{eq:cover}. Then $x_e\geq 1/\tau$ for every edge $e$, and the vertex equations give $\tau\geq r$. Since $p=rn/2$, we have
\begin{equation*}
B_x\leq p(\tau-1),\qquad \eta=p-3n/2+2=(r-3)n/2+2>0.
\end{equation*}
By Lemma~\ref{lem:count},
\begin{equation*}
L\geq\frac{\eta^2}{8B_x}\geq\frac{((r-3)n/2+2)^2}{8p(\tau-1)}
 \geq\frac{(r-3)^2n}{16r(\tau-1)}.
\end{equation*}
By Lemma~\ref{lem:tree}, $\tau\leq 12(r-s)L/\log 2$. Thus
\begin{equation*}
\frac{12(r-s)}{\log 2}L^2\geq L(\tau-1)\geq\frac{(r-3)^2n}{16r}.
\end{equation*}
Taking square roots gives the result.
\end{proof}

\begin{proof}(Proof of Theorem \ref{thm:growth}:)
For $r=3$, the graphs in $\mathcal{G}_3(n)$ are bridgeless by the proof of Lemma~\ref{lem:join}. By Esperet et al.~\cite{Esperet2011} and Lemma~\ref{lem:fill}, $2^{n/3656}\leq f_3(n)\leq 3^{n/2}$ for every even $n\geq 6$. Hence $f_3(n)=\exp(\Theta(n))$.

Fix $r\geq 4$. Taking the minimum over $G\in\mathcal{G}_r(n)$ in Proposition~\ref{prop:lower} and using Proposition~\ref{prop:upper}, we get $\log f_r(n)=\Theta_r(\sqrt n)$ for all sufficiently large even $n$. Thus $f_r(n)=\exp(\Theta_r(\sqrt n))$.
\end{proof}

\section*{Acknowledgements}

\noindent

We developed the proof of result through discussions with an AI assistant. We also used the assistant to refine the choice of parameters, polish the exposition. We take responsibility for the mathematical content of the paper and its presentation.

\vskip 3mm
\end{spacing}
\end{document}